\documentclass[11pt]{amsart}

\usepackage[T1]{fontenc}
\usepackage{lmodern}
\usepackage{amsmath,amssymb,amsthm}
\usepackage{microtype}
\usepackage[hidelinks]{hyperref}
\hypersetup{
  pdftitle={Tripods, Overpartitions, and Parity-Restricted Companions},
  pdfauthor={George E. Andrews and Mohamed El Bachraoui}
}

\newcommand{\qpoch}[3]{(#1;#2)_{#3}}
\newcommand{\qinf}[2]{(#1;#2)_{\infty}}

\theoremstyle{plain}
\newtheorem{theorem}{Theorem}[section]
\newtheorem{corollary}[theorem]{Corollary}
\newtheorem{conjecture}[theorem]{Conjecture}

\theoremstyle{definition}
\newtheorem{definition}[theorem]{Definition}

\numberwithin{equation}{section}

\begin{document}
\raggedbottom

\title[Tripods and parity-restricted companions]{Tripods, Overpartitions,\\
and Parity-Restricted Companions}
\date{December 2026}
\author[G. E. Andrews]{George E. Andrews}
\address{The Pennsylvania State University, University Park, Pennsylvania 16802}
\email{andrews@math.psu.edu}
\author[M. El Bachraoui]{Mohamed El Bachraoui}
\thanks{First author partially supported by Simons Foundation Grant 633284.}
\address{Department of Mathematical Sciences, United Arab Emirates University,
P.O. Box 15551, Al Ain, United Arab Emirates}
\email{melbachraoui@uaeu.ac.ae}

\begin{abstract}
We study ordinary tripods, two overpartition companions, and
parity-restricted tripods with even branches and odd towers.  We derive
analytic generating-function identities for these models and their
tower-length refinements.  We also evaluate the overpartition generating
functions, relate the mixed-center series to a classical false theta
identity, and give a bijection for its tower-length refinement.
We establish coefficient-positivity results for signed-denominator
companions and formulate conjectures about their remaining sign patterns.
\end{abstract}
\maketitle

\section{Introduction and results}

For $r\geq0$, write
\[
\qpoch{a}{q}{r}=\prod_{j=0}^{r-1}(1-aq^j),
\qquad
\qinf{a}{q}=\prod_{j=0}^{\infty}(1-aq^j).
\]
We regard the generating functions as formal power series in $q$,
with polynomial coefficients in $z$ for the tower-length refinements.
Analytically, the identities hold for $|q|<1$ whenever the series
involved converge; $|zq|<1$ suffices for all three tower-length
refinements.
Our earlier work on corners \cite{AndrewsElBachraouiCorners} used
transformations of ordinary basic hypergeometric series to study
partition identities.  This suggested
looking for related combinatorial constructions through basic
$q$-Appell series.  In particular, Andrews's work on the first basic
$q$-Appell function \cite{Andrews1972,Andrews2025}, including its
reduction to an ordinary basic hypergeometric series, motivated the
introduction of tripods.  Although suggested by the study of corners,
tripods are different from three-dimensional corners.  The
$q$-Appell connection is explained at the end of
Section~\ref{sec:parity}.

The tripod picture has three branches joined at two entries.
For an ordinary tripod, these entries are determined by the maxima
of the two side partitions, so they need not be specified separately.
The same picture suggests variations involving parity restrictions
and overpartitions.

\begin{definition}\label{def:tripod}
A \emph{tripod} is a triple $(\alpha,\beta,\gamma)$ of ordinary
partitions.  Let $m$ and $n$ be the largest parts of $\alpha$ and
$\beta$, respectively, with the largest part of an empty partition
defined to be $0$.  Every part of $\gamma$ is required to be strictly
greater than $m+n$.  The weight of the tripod is
$|\alpha|+|\beta|+|\gamma|$.  Empty branches are permitted.

Let $\tau(N)$ be the number of ordinary tripods of weight $N$, and put
\[
T(q)=\sum_{N\geq0}\tau(N)q^N.
\]
\end{definition}

For example, consider tripods of weight $3$.  If the tower is
empty, the possible distributions of total weight between the two
side partitions give $3+2+2+3=10$ tripods.  If the tower is
nonempty, the five admissible triples are
\[
\begin{gathered}
(\varnothing,\varnothing,(3)),\qquad
(\varnothing,\varnothing,(2,1)),\qquad
(\varnothing,\varnothing,(1,1,1)),\\
((1),\varnothing,(2)),\qquad
(\varnothing,(1),(2)).
\end{gathered}
\]
Thus $\tau(3)=10+5=15$.

Let $p(N)$ and $p_2(N)$ count ordinary and two-colored partitions
of $N$, respectively, with $p(0)=p_2(0)=1$.  Thus
\[
\sum_{N\geq0}p(N)q^N=\frac{1}{(q;q)_\infty},\qquad
\sum_{N\geq0}p_2(N)q^N=\frac{1}{(q;q)_\infty^2}.
\]

Our main results are generating-function identities for ordinary,
overpartition, mixed-center, and even-center tripods.  The relation
between even-center and ordinary tripods is given in
Theorem~\ref{thm:even-dilation}.
We also establish positivity results for signed-denominator series,
formulate conjectures about their coefficients, and record partition
congruences obtained from classical congruences.

The ordinary tripod series can be expressed using partition generating
functions.

\begin{theorem}\label{thm:ordinary}
The generating function $T(q)$ satisfies
\begin{equation}\label{eq:T}
T(q)=\sum_{m,n\geq0}
 \frac{q^{m+n}}{(q;q)_m(q;q)_n(q^{m+n+1};q)_\infty}
=\frac{1}{q}\left(
\frac{1}{(q;q)_\infty^2}-\frac{1}{(q;q)_\infty}\right).
\end{equation}
\end{theorem}

The ordinary tripod numbers are differences of partition numbers.

\begin{corollary}\label{cor:partition}
For every $N\geq0$,
\[
\tau(N)=p_2(N+1)-p(N+1).
\]
\end{corollary}

We refine the ordinary series by the number of tower parts.

\begin{theorem}\label{thm:tower-refinement}
Let $\tau_r(N)$ count ordinary tripods of weight $N$ with $r$
tower parts.  Then
\begin{align}
T(z,q)&:=\sum_{N,k\geq0}\tau_k(N)z^k q^N
 =\sum_{k\geq0}\frac{z^k q^k}
 {(q;q)_k(q^{k+1};q)_\infty^2}\notag\\
&=\frac{1}{(q;q)_\infty^2}
 \sum_{k\geq0}z^k q^k(q;q)_k.\label{eq:tower-refinement}
\end{align}
In particular, $T(1,q)=T(q)$.  Moreover, $\tau_r(N)$ counts
two-colored partitions of $N+1$ whose red parts are nonempty and
have smallest part $r+1$.
\end{theorem}

Note that the two-colored interpretation in
Theorem~\ref{thm:tower-refinement} also gives a comparison with ordinary
corners.  Let $c(N)$ count ordinary corners of weight $N$.  By
\cite[Theorem~4.2]{AndrewsElBachraouiCorners}, $c(N)$ counts two-colored
partitions of $N+1$ whose largest part occurs exactly once and is red.
Every such partition has a red part, and thus
\[
c(0)=\tau(0)=1,\qquad c(N)<\tau(N)\quad(N\geq1).
\]
The inequality is strict for $N\geq1$: the partition of $N+1$
consisting of $N+1$ red parts, each equal to $1$, is counted by
$\tau(N)$ but not by $c(N)$, since its largest part occurs more
than once.

The classical partition congruences give a corresponding
congruence for ordinary tripods.

\begin{corollary}\label{cor:ordinary-modfive}
For every $N\geq0$,
\begin{equation}\label{eq:ordinary-modfive}
\tau(5N+3)\equiv0\pmod5.
\end{equation}
\end{corollary}

In an overpartition, the first occurrence of each part size may
be overlined.

An \emph{unrestricted first-side overpartition tripod} has an
overpartition $\alpha$ in place of the ordinary first branch; its largest
part may be overlined.  A \emph{non-overlined-maximum tripod} is an
unrestricted first-side overpartition tripod in which $\alpha$ is
empty or its largest part has at least one non-overlined occurrence.
Let $u(N)$ and $v(N)$ count these two kinds of objects of weight $N$,
respectively, and set
\[
U(q)=\sum_{N\geq0}u(N)q^N,
\qquad
V(q)=\sum_{N\geq0}v(N)q^N.
\]
\noindent\textbf{Example.}
For $\alpha=(\overline{2},1)$, $\beta=(1)$, and $\gamma=(4)$,
the threshold is $2+1=3$ and the weight is $3+1+4=8$.
The maximum of $\alpha$ is only overlined, so this tripod is counted
by $U$ and $U-V$ but not by $V$.  Replacing $\alpha$ by
$(\overline{2},2,1)$ gives a tripod of weight $10$ counted by both
$U$ and $V$.

For a fixed largest part $m$, the non-overlined-maximum condition
leads to the factor $(-q;q)_m$ in \eqref{eq:V}.

The two overpartition models admit the following evaluations.

\begin{theorem}\label{thm:products}
We have
\begin{align}
U(q)
&=\sum_{m,n\geq0}
  \frac{\qpoch{-1}{q}{m}q^{m+n}}
       {\qpoch{q}{q}{m}\qpoch{q}{q}{n}
        \qinf{q^{m+n+1}}{q}}
 =\frac{1}{1+q}\left(
 \frac{2(-q;q)_\infty}{(q;q)_\infty^2}
 -\frac{1}{(q;q)_\infty}\right),
 \label{eq:U}\\
V(q)
&=\sum_{m,n\geq0}
  \frac{\qpoch{-q}{q}{m}q^{m+n}}
       {\qpoch{q}{q}{m}\qpoch{q}{q}{n}
        \qinf{q^{m+n+1}}{q}}
 =\frac{1}{2q}\left(
 \frac{(-q;q)_\infty}{(q;q)_\infty^2}
 -\frac{1}{(q;q)_\infty}\right).
 \label{eq:V}
\end{align}
\end{theorem}

In \eqref{eq:V}, the numerator of the product expression has
zero constant term, so division by $q$ is valid in the ring
of formal power series.

Note that the two evaluations also give
\begin{align}
(1+q)U(q)-2qV(q)
 &=\frac{(-q;q)_\infty}{(q;q)_\infty^2},\label{eq:comp1}\\
(1+q)U(q)-4qV(q)
 &=\frac{1}{(q;q)_\infty}.\label{eq:comp2}
\end{align}

The difference of the two overpartition series has a direct
combinatorial interpretation.

\begin{corollary}\label{cor:positive}
The series $H(q)=U(q)-V(q)$ counts tripods whose first branch has a
largest part that occurs exactly once and is overlined.  Moreover,
\begin{equation}\label{eq:H}
H(q)=\sum_{\substack{m\geq1\\ n\geq0}}
 \frac{q^{m+n}\qpoch{-q}{q}{m-1}}
 {\qpoch{q}{q}{m-1}\qpoch{q}{q}{n}
  \qinf{q^{m+n+1}}{q}}
=q+2q^2+7q^3+14q^4+32q^5+\cdots.
\end{equation}
\end{corollary}

\section{Parity-restricted tripods and the \texorpdfstring{$q$}{q}-Appell connection}
\label{sec:parity}

The two parity-restricted models have the same restrictions on their
branches and tower but differ in their distinguished entries.

\noindent\textbf{Definition.}
Let $m,n\geq0$, and let $\alpha',\beta',\gamma$ be ordinary
partitions such that every part of $\alpha'$ is even and at most
$2m$, every part of $\beta'$ is even and at most $2n$, and every
part of $\gamma$ is odd and strictly greater than $2m+2n$.
A \emph{mixed-center tripod} consists of these partitions together
with the ordered distinguished entries $(m,2n)$; it is written
$(m,2n;\alpha',\beta',\gamma)$ and has weight
\[
 m+2n+|\alpha'|+|\beta'|+|\gamma|.
\]
An \emph{even-center tripod} has distinguished entries $(2m,2n)$.
It is written $(2m,2n;\alpha',\beta',\gamma)$ and has weight
\[
 2m+2n+|\alpha'|+|\beta'|+|\gamma|.
\]
The distinguished entries are part of the data, not parts of
$\alpha'$ or $\beta'$, and contribute to the weight separately
from the branches.  Empty branches and towers, and zero distinguished
entries, are permitted.  In the mixed-center model, the first branch
may contain parts larger than the distinguished entry $m$.

We study the mixed-center model first; the even-center model is
related to ordinary tripods by weight dilation.

Let $w(N)$ denote the number of mixed-center tripods of weight $N$,
and define
\[
W(q)=\sum_{N\geq0}w(N)q^N.
\]

\begin{theorem}\label{thm:mixed-centers}
We have
\begin{align}
W(q)
&=\sum_{m,n\geq0}
 \frac{q^{m+2n}}
 {(q^2;q^2)_m(q^2;q^2)_n
  (q^{2m+2n+1};q^2)_\infty}\notag\\
&=\frac{1}{(q;q)_\infty}
  \sum_{k\geq0}q^k(q;q^2)_k\notag\\
&=\frac{1}{(q;q)_\infty}
  \sum_{j\geq0}(-1)^j q^{3j^2+2j}(1+q^{2j+1}).
\label{eq:mixed-series}
\end{align}
\end{theorem}

Note that the false theta series $f_O(q)$ in
\cite[(2.12)]{AndrewsElBachraouiCorners} and its odd-corner companion
$C_\nu(q)$ in \cite[Proposition~5.9, (5.13)]{AndrewsElBachraouiCorners}
satisfy
\[
(q;q)_\infty W(q)=f_O(-q),\qquad
(q^2;q^2)_\infty W(q^2)=C_\nu(q).
\]
Indeed, the cited identities give
\[
 f_O(-q)=\sum_{j\geq0}(-1)^j q^{3j^2+2j}(1+q^{2j+1}),
 \qquad C_\nu(q)=f_O(-q^2).
\]
Thus these relations use the same classical false theta series;
no new false theta identity is needed.

Recording tower length gives a refinement of the mixed-center series.

\begin{theorem}\label{thm:parity-tower-refinement}
Let $w_r(N)$ count mixed-center tripods of weight $N$ with
$r$ tower parts.  Then
\begin{equation}\label{eq:mixed-tower-refinement}
 W(z,q):=\sum_{N,k\geq0}w_k(N)z^k q^N
 =\frac{1}{(q;q)_\infty}
  \sum_{k\geq0}z^k q^k(q;q^2)_k.
\end{equation}
For $N\geq r$, the number $w_r(N)$ also counts partitions of $N-r$
whose odd parts are all at least $2r+1$. For $N<r$, we have $w_r(N)=0$.
\end{theorem}

The false theta expansion also gives an alternating formula
for the mixed-center counts.

\begin{corollary}\label{cor:mixed-partition-sum}
With $p(k)=0$ for $k<0$, we have, for every $N\geq0$,
\[
w(N)=\sum_{j\geq0}(-1)^j
 \bigl(p(N-3j^2-2j)+p(N-3j^2-4j-1)\bigr)\geq0.
\]
\end{corollary}

Euler's pentagonal number theorem
\cite[(1.3.1)]{AndrewsTheory} states that
\begin{equation}\label{eq:euler-pentagonal}
(q;q)_\infty
 =\sum_{j\in\mathbb Z}(-1)^j q^{j(3j-1)/2}.
\end{equation}
Together with \eqref{eq:mixed-series}, this gives a recurrence.
The relevant exponent classes modulo $5$ are discussed in
\cite[Sec.~1]{AhlgrenKimLovejoy}.  Set $w(k)=0$ for $k<0$.

\begin{corollary}\label{cor:mixed-pentagonal}
For every $N\geq0$,
\begin{equation}\label{eq:mixed-pentagonal-recurrence}
\begin{aligned}
&\sum_{j\in\mathbb Z}(-1)^j
 w\left(N-\frac{j(3j-1)}2\right)\\
&\qquad=
\begin{cases}
(-1)^k,
 &\begin{aligned}[t]
   &\text{if }N=3k^2+2k\text{ or }N=3k^2+4k+1\\
   &\text{for some }k\geq0,
  \end{aligned}\\
0,&\text{otherwise}.
\end{cases}
\end{aligned}
\end{equation}
In particular, the left-hand side is zero if $3N+1$ is not a
square.  This includes $N=5k+2$ and $N=5k+4$ for every $k\geq0$.
\end{corollary}

\subsection*{The even-center companion}
We next consider the even-center tripods.  Their generating function is
\[
E(q)=\sum_{m,n\geq0}
 \frac{q^{2m+2n}}
 {(q^2;q^2)_m(q^2;q^2)_n
  (q^{2m+2n+1};q^2)_\infty}.
\]

Let $e_r(N)$ count even-center tripods of weight $N$ with $r$
tower parts, and define
\[
 E(z,q)=\sum_{N,k\geq0}e_k(N)z^k q^N.
\]

The even-center refinement is related to the ordinary series by
a simple substitution.

\begin{theorem}\label{thm:even-dilation}
The generating functions satisfy
\begin{equation}\label{eq:even-dilation-generating}
 E(z,q)=T(z/q,q^2).
\end{equation}
Consequently, for every $r,k\geq0$,
\begin{equation}\label{eq:weight-dilation}
 e_r(2k+r)=\tau_r(k+r),\qquad e_r(2k+r+1)=0.
\end{equation}
\end{theorem}

The even-center generating functions have the following
single-series representations.

\begin{corollary}\label{cor:even-center-series}
The tower-length refinement satisfies
\begin{equation}\label{eq:even-tower-refinement}
 E(z,q)=\frac{1}{(q^2;q^2)_\infty^2}
 \sum_{k\geq0}z^k q^k(q^2;q^2)_k.
\end{equation}
In particular, setting $z=1$ gives
\begin{equation}\label{eq:even-series}
E(q)=\frac{1}{(q^2;q^2)_\infty^2}
  \sum_{k\geq0}q^k(q^2;q^2)_k.
\end{equation}
A second single-series representation is
\begin{equation}\label{eq:even-single}
E(q)=\frac{1}{q(q^2;q^2)_\infty^2}
  \sum_{j\geq1}
   \frac{(-1)^{j-1}q^{j^2}}{(q;q^2)_j}.
\end{equation}
\end{corollary}

The zero- and one-part tower refinements also yield the following
congruences for the parity-restricted models.

\begin{corollary}\label{cor:parity-modfive}
For every $N\geq0$,
\[
\begin{aligned}
e_0(10N+8)&\equiv0\pmod5,
&w_0(5N+4)&\equiv0\pmod5,\\
\sum_{j=0}^{5N+4}e_1(2j+1)&\equiv0\pmod5,
&\sum_{j=0}^{5N+5}w_1(j)&\equiv0\pmod5.
\end{aligned}
\]
\end{corollary}

\subsection*{The \texorpdfstring{$q$}{q}-Appell connection}
The three tower-length generating functions have a common expression
through the first basic $q$-Appell function.

For the first basic Appell function we use the convention of
\cite[(17.4.5)]{DLMF}; see also \cite{GasperRahman}:
\begin{equation}\label{eq:first-appell-definition}
\Phi^{(1)}(a;b,b';c;q;x,y)
=\sum_{m,n\geq0}
\frac{(a;q)_{m+n}(b;q)_m(b';q)_n x^m y^n}
     {(c;q)_{m+n}(q;q)_m(q;q)_n}.
\end{equation}
Its reduction at $b=b'=c=0$ is the specialization of
\cite[(17.11.1)]{DLMF}; see also
\cite{Andrews1972,Andrews2025}:
\begin{equation}\label{eq:first-appell-reduction}
\Phi^{(1)}(a;0,0;0;q;x,y)
=\frac{(a;q)_\infty}
 {(x;q)_\infty(y;q)_\infty}
\sum_{k\geq0}\frac{a^k(x;q)_k(y;q)_k}{(q;q)_k}.
\end{equation}
For the analytic derivation, assume $|q|,|a|,|x|,|y|<1$.
Apply the $q$-binomial theorem \eqref{eq:q-binomial-background}
with numerator parameter zero and argument $aq^{m+n}$. Splitting
$(a;q)_\infty$ at $m+n$ then gives
\[
(a;q)_{m+n}
=\frac{(a;q)_\infty}{(aq^{m+n};q)_\infty}
=(a;q)_\infty\sum_{k\geq0}
 \frac{a^k q^{k(m+n)}}{(q;q)_k}.
\]
Substitution into \eqref{eq:first-appell-definition} at $b=b'=c=0$
gives an absolutely convergent triple series. Indeed, the factors
$|(q;q)_j|$ are bounded below by
$\prod_{\ell\geq1}(1-|q|^\ell)>0$, and the numerator of each term,
apart from the common factor $(a;q)_\infty$, has absolute value
at most $|a|^k|x|^m|y|^n$. Applying the $q$-binomial theorem to
the sums over $m$ and $n$ gives
\[
\begin{aligned}
\Phi^{(1)}(a;0,0;0;q;x,y)
&=(a;q)_\infty\sum_{k\geq0}\frac{a^k}{(q;q)_k}
  \left(\sum_{m\geq0}\frac{(xq^k)^m}{(q;q)_m}\right)
  \left(\sum_{n\geq0}\frac{(yq^k)^n}{(q;q)_n}\right)\\
&=(a;q)_\infty\sum_{k\geq0}
  \frac{a^k}{(q;q)_k(xq^k;q)_\infty(yq^k;q)_\infty},
\end{aligned}
\]
which is \eqref{eq:first-appell-reduction} since
$(xq^k;q)_\infty=(x;q)_\infty/(x;q)_k$, and similarly for $y$.

For $d=1,2$, observe that
\[
\frac{(zq;q^d)_{m+n}}{(zq;q^d)_\infty}
=\frac{1}{(zq^{d(m+n)+1};q^d)_\infty}.
\]
Thus the three tower products give the specializations
\begin{align}
(zq;q)_\infty T(z,q)
 &=\Phi^{(1)}(zq;0,0;0;q;q,q),
 \label{eq:tripod-appell-ordinary}\\
(zq;q^2)_\infty E(z,q)
 &=\Phi^{(1)}(zq;0,0;0;q^2;q^2,q^2),
 \label{eq:tripod-appell-even}\\
(zq;q^2)_\infty W(z,q)
 &=\Phi^{(1)}(zq;0,0;0;q^2;q,q^2).
 \label{eq:tripod-appell-mixed}
\end{align}
Formula \eqref{eq:first-appell-reduction} now gives
\begin{align*}
T(z,q)
 &=\frac{1}{(q;q)_\infty^2}
   \sum_{k\geq0}z^kq^k(q;q)_k,\\
E(z,q)
 &=\frac{1}{(q^2;q^2)_\infty^2}
   \sum_{k\geq0}z^kq^k(q^2;q^2)_k,\\
W(z,q)
 &=\frac{1}{(q;q^2)_\infty(q^2;q^2)_\infty}
   \sum_{k\geq0}
    \frac{(zq)^k(q;q^2)_k(q^2;q^2)_k}{(q^2;q^2)_k}\\
 &=\frac{1}{(q;q)_\infty}
   \sum_{k\geq0}z^kq^k(q;q^2)_k.
\end{align*}
These agree with \eqref{eq:tower-refinement},
\eqref{eq:even-tower-refinement}, and
\eqref{eq:mixed-tower-refinement}, respectively.
In each specialization the summand indexed by $m,n,k$ is divisible
by $q^{m+n+k}$, so the derivation also holds coefficientwise
in $\mathbb Z[z][[q]]$.

\section{Positivity results and conjectures}\label{sec:positivity}

We now replace selected denominator factors $1-q^j$ by $1+q^j$.
Some resulting series have nonnegative coefficients, whereas
others exhibit more complicated sign patterns.  We also consider
parity-restricted analogues.

The ordinary family satisfies the following positivity result.

\begin{theorem}\label{thm:signed-denominators}
For $a,b,c\in\{1,-1\}$, define
\begin{equation}\label{eq:signed-family}
F_{a,b,c}(q)=\sum_{m,n\geq0}
\frac{q^{m+n}}{(aq;q)_m(bq;q)_n(cq^{m+n+1};q)_\infty}.
\end{equation}
If $a=1$ or $b=1$, the coefficients of $F_{a,b,c}(q)$ are
nonnegative integers.  Apart from $F_{1,1,1}(q)=T(q)$, the three
cases, up to interchanging $a$ and $b$, have expansions
\begin{align}
F_{-1,1,1}(q)
&=\sum_{m\geq0}\frac{q^m}
 {(q^2;q^2)_m(1-q^{m+1})(q^{m+1};q)_\infty},
\label{eq:signed-minus-plus-plus}\\
F_{1,1,-1}(q)
&=\sum_{m\geq0}\frac{q^m}
 {(q;q)_m^2(1-q^{2m+2})(q^{m+2};q)_\infty},
\label{eq:signed-plus-plus-minus}\\
F_{-1,1,-1}(q)
&=\sum_{m\geq0}\frac{q^m}
 {(q^2;q^2)_{m+1}(q^{m+2};q)_\infty}.
\label{eq:signed-minus-plus-minus}
\end{align}
\end{theorem}

The remaining double-signed ordinary case suggests a stronger
positivity property.

\begin{conjecture}\label{conj:double-signed}
The series $(q^2;q^2)_\infty F_{-1,-1,1}(q)$ has nonnegative
integer coefficients.  Consequently, so does $F_{-1,-1,1}(q)$.
\end{conjecture}

The product series begins
\[
(q^2;q^2)_\infty F_{-1,-1,1}(q)
=1+3q+2q^2+4q^3+q^4+4q^5+3q^6+6q^7+\cdots.
\]
Its coefficients have been checked to be nonnegative through $q^{100}$
by exact expansion.

The all-negative companion has a contrasting sign pattern.
Its expansion begins
\[
F_{-1,-1,-1}(q)
=1+q+q^2-q^3+q^4-4q^5+3q^6-9q^7+\cdots.
\]
These coefficients suggest the following alternating-sign and
growth conjecture.

\begin{conjecture}\label{conj:alternating}
If $F_{-1,-1,-1}(q)=\sum_{N\geq0}a(N)q^N$, then
$(-1)^Na(N)>0$ for every $N\geq2$.  Moreover,
$a(2N+2)>a(2N)$ for $N\geq2$, and
$-a(2N+3)>-a(2N+1)$ for $N\geq1$.
Consequently, no coefficient vanishes, the series has infinitely
many positive and infinitely many negative coefficients, and its
coefficients do not assume every integer value.
\end{conjecture}

The last assertion would follow from the displayed initial coefficients:
$a(0)=a(1)=a(2)=a(4)=1$ and $a(6)=3$.  Under the conjectured
sign pattern and strict increase of $a(2N)$ for $N\geq2$, the
integer $2$ cannot occur as a coefficient.

The sign assertion and both growth inequalities have been verified
by exact expansion through degree $500$.

The parity-restricted series have analogous signed companions.
Varying the two even-branch denominators and the odd-tower denominator
independently, for $a,b,c\in\{1,-1\}$ define
\begin{align}
E_{a,b,c}(q)
&=\sum_{m,n\geq0}\frac{q^{2m+2n}}
 {(aq^2;q^2)_m(bq^2;q^2)_n
  (cq^{2m+2n+1};q^2)_\infty},
 \label{eq:parity-even-signed}\\
W_{a,b,c}(q)
&=\sum_{m,n\geq0}\frac{q^{m+2n}}
 {(aq^2;q^2)_m(bq^2;q^2)_n
  (cq^{2m+2n+1};q^2)_\infty}.
 \label{eq:parity-mixed-signed}
\end{align}
Thus $E_{1,1,1}(q)=E(q)$ and $W_{1,1,1}(q)=W(q)$.
Interchanging $a$ and $b$ preserves $E_{a,b,c}$ but need not
preserve $W_{a,b,c}$.

The even-center signed family satisfies a tower-sign symmetry.

\begin{theorem}\label{thm:even-signed-positive}
If $c=1$ and at least one of $a,b$ equals $1$, then
$E_{a,b,c}(q)$ has strictly positive integer coefficients.  For all
$a,b\in\{1,-1\}$,
\[
E_{a,b,-1}(q)=E_{a,b,1}(-q),
\qquad [q]E_{a,b,-1}(q)=-1.
\]
In particular, none of the even-center companions with $c=-1$
is coefficientwise nonnegative.
\end{theorem}

For the mixed-center series, the factor $q^m$ in place of $q^{2m}$
leads to different positivity behavior.

\begin{theorem}\label{thm:mixed-signed-positive}
For all $b,c\in\{1,-1\}$, the series $W_{1,b,c}(q)$ has
nonnegative integer coefficients, as does $W_{-1,1,1}(q)$.
By contrast, for $b\in\{1,-1\}$,
\[
[q^3]W_{-1,b,-1}(q)=-1.
\]
Thus these last two companions are not coefficientwise nonnegative.
\end{theorem}

The two remaining double-signed parity companions lead to the
following conjecture.

\begin{conjecture}\label{conj:parity-double-signed}
Both $(q^4;q^4)_\infty E_{-1,-1,1}(q)$ and
$(q^4;q^4)_\infty W_{-1,-1,1}(q)$ have nonnegative integer
coefficients.  Consequently, $E_{-1,-1,1}(q)$ and
$W_{-1,-1,1}(q)$ have nonnegative coefficients.
\end{conjecture}

The two product series begin, respectively,
\begin{align*}
1+q+3q^2+2q^3+2q^4+4q^5+3q^6+3q^7+\cdots,\\
1+2q+3q^2+3q^3+3q^4+3q^5+2q^6+5q^7+\cdots.
\end{align*}
Both have been checked through degree $160$ by exact expansion.

\section{Proofs of the ordinary and overpartition formulas}

\begin{proof}[Proof of Theorem~\ref{thm:ordinary}]
For fixed $m,n\geq0$, the generating functions for side partitions
with largest parts $m,n$ are $q^m/(q;q)_m$ and $q^n/(q;q)_n$,
respectively; the value $0$ denotes an empty side partition.
The tower parts are at least $m+n+1$, so their generating function
is $1/(q^{m+n+1};q)_\infty$.  This proves the first equality
in \eqref{eq:T}.

We will require the $q$-binomial theorem
\cite[(2.2.1)]{AndrewsTheory}, stating that
\begin{equation}\label{eq:q-binomial-background}
\sum_{n\geq0}\frac{(a;q)_n}{(q;q)_n}t^n
 =\frac{(at;q)_\infty}{(t;q)_\infty}.
\end{equation}
Applying \eqref{eq:q-binomial-background}
with $a=0$ and $t=q^{m+n+1}$, we obtain
\[
\frac{1}{(q^{m+n+1};q)_\infty}
 =\sum_{k\geq0}\frac{q^{k(m+n+1)}}{(q;q)_k}.
\]
Substitution into the double sum in \eqref{eq:T} yields
\begin{align*}
T(q)
 &=\sum_{m,n,k\geq0}
   \frac{q^{m+n+k(m+n+1)}}{(q;q)_m(q;q)_n(q;q)_k}\\
 &=\sum_{k\geq0}\frac{q^k}{(q;q)_k}
   \left(\sum_{m\geq0}\frac{q^{(k+1)m}}{(q;q)_m}\right)
   \left(\sum_{n\geq0}\frac{q^{(k+1)n}}{(q;q)_n}\right).
\end{align*}
Here we used
$m+n+k(m+n+1)=k+(k+1)m+(k+1)n$ to separate the
sums over the two side partitions.

Apply \eqref{eq:q-binomial-background} again, now with $a=0$
and $t=q^{k+1}$.  It gives, for each fixed $k$,
\[
\sum_{m\geq0}\frac{q^{(k+1)m}}{(q;q)_m}
 =\frac{1}{(q^{k+1};q)_\infty},
\]
and the same formula holds for the sum over $n$.  Therefore
\[
T(q)=\sum_{k\geq0}
 \frac{q^k}{(q;q)_k(q^{k+1};q)_\infty^2}
 =\frac1{(q;q)_\infty^2}\sum_{k\geq0}q^k(q;q)_k,
\]
where the last equality follows from
$(q;q)_\infty=(q;q)_k(q^{k+1};q)_\infty$.

Finally,
$(q;q)_k-(q;q)_{k+1}=q^{k+1}(q;q)_k$.  Summing this
identity for $0\leq k\leq M$ gives
\[
q\sum_{k=0}^{M}q^k(q;q)_k=1-(q;q)_{M+1},
\]
which, as $M\to\infty$ coefficientwise, gives
\[
\sum_{k\geq0}q^k(q;q)_k
 =\frac{1-(q;q)_\infty}{q}.
\]
This proves the second equality in \eqref{eq:T}.
\end{proof}

\begin{proof}[Proof of Corollary~\ref{cor:partition}]
Compare coefficients in \eqref{eq:T}, using the definitions
of $p(N)$ and $p_2(N)$.
\end{proof}

\begin{proof}[Proof of Theorem~\ref{thm:tower-refinement}]
Fix the largest parts $m,n$ of the two side partitions, taking
$m=0$ or $n=0$ for an empty side.  As in the proof of Theorem~\ref{thm:ordinary}, their
generating functions are $q^m/(q;q)_m$ and $q^n/(q;q)_n$.
Marking each tower part by $z$ therefore gives
\[
 T(z,q)=\sum_{m,n\geq0}
 \frac{q^{m+n}}{(q;q)_m(q;q)_n
 (zq^{m+n+1};q)_\infty}.
\]
The $q$-binomial theorem \eqref{eq:q-binomial-background}, with
$a=0$ and $t=zq^{m+n+1}$, expands the tower factor as
\[
 \frac1{(zq^{m+n+1};q)_\infty}
 =\sum_{k\geq0}\frac{z^k q^{k(m+n+1)}}{(q;q)_k}.
\]
The sums over $m$ and $n$ now separate, and \eqref{eq:q-binomial-background} with $a=0$,
$t=q^{k+1}$ yields
\begin{align*}
 T(z,q)&=\sum_{k\geq0}\frac{z^kq^k}{(q;q)_k}
 \left(\sum_{m\geq0}\frac{q^{(k+1)m}}{(q;q)_m}\right)^2\\
 &=\sum_{k\geq0}\frac{z^kq^k}
 {(q;q)_k(q^{k+1};q)_\infty^2}
 =\frac1{(q;q)_\infty^2}\sum_{k\geq0}z^k q^k(q;q)_k.
\end{align*}
We now prove the two-colored interpretation.  Fix $k\geq0$.
Red partitions with all parts at least $k+1$, including the
empty partition, have generating function
$1/(q^{k+1};q)_\infty$.  Those with all parts at least $k+2$
have generating function $1/(q^{k+2};q)_\infty$.
Their difference counts precisely the \emph{nonempty} red
partitions whose smallest part is $k+1$.  Indeed,
\begin{align*}
\frac{1}{(q^{k+1};q)_\infty}
 -\frac{1}{(q^{k+2};q)_\infty}
 &=\frac{1-(1-q^{k+1})}{(q^{k+1};q)_\infty}\\
 &=\frac{q^{k+1}}{(q^{k+1};q)_\infty}.
\end{align*}
There is no restriction on the blue parts, whose generating
function is $1/(q;q)_\infty$.  Hence the two-colored partitions
in question have generating function
\[
\frac{q^{k+1}}{(q^{k+1};q)_\infty(q;q)_\infty}
 =\frac{q^{k+1}(q;q)_k}{(q;q)_\infty^2}
 =q[z^k]T(z,q),
\]
where the middle equality uses
$(q;q)_\infty=(q;q)_k(q^{k+1};q)_\infty$ and the last
uses \eqref{eq:tower-refinement}.
Thus the number of these partitions of $N+1$ is
$\tau_k(N)$, as claimed.
\end{proof}

\begin{proof}[Proof of Corollary~\ref{cor:ordinary-modfive}]
For the congruence we need Jacobi's cubic identity
\cite[(2.2.10)]{AndrewsTheory}:
\begin{equation}\label{eq:jacobi-cube}
(q;q)_\infty^3
 =\sum_{j\geq0}(-1)^j(2j+1)q^{j(j+1)/2}.
\end{equation}
Ramanujan's five-dissection identity \cite[(27.14.15)]{DLMF} is
\begin{equation}\label{eq:ramanujan-five}
\sum_{N\geq0}p(5N+4)q^N
 =5\frac{(q^5;q^5)_\infty^5}{(q;q)_\infty^6}.
\end{equation}

We first show that $p_2(5N+4)\equiv0\pmod5$.
The congruence $(1-x)^5\equiv1-x^5\pmod5$ gives
\begin{equation}\label{eq:p2modfive}
\frac{1}{(q;q)_\infty^2}
\equiv\frac{(q;q)_\infty^3}{(q^5;q^5)_\infty}
\pmod5.
\end{equation}
Use Jacobi's identity \eqref{eq:jacobi-cube}.
The triangular exponents $j(j+1)/2$ are congruent to $0$, $1$,
or $3$ modulo $5$, never $4$. The reciprocal of the denominator
in \eqref{eq:p2modfive} is a series in $q^5$, so multiplication by
it preserves these exponent classes. Thus $p_2(5N+4)\equiv0\pmod5$.
Ramanujan's five-dissection
\eqref{eq:ramanujan-five} gives $p(5N+4)\equiv0\pmod5$.
Applying
Corollary~\ref{cor:partition} with $N$ replaced by $5N+3$
finishes the proof.
\end{proof}

\begin{proof}[Proof of Theorem~\ref{thm:products}]
We first record the fixed-maximum factors.  For $m\geq1$, the
generating function for overpartitions whose largest part is exactly
$m$ is
\begin{align*}
\frac{\qpoch{-q}{q}{m}}{\qpoch{q}{q}{m}}
 -\frac{\qpoch{-q}{q}{m-1}}{\qpoch{q}{q}{m-1}}
&=\frac{2q^m\qpoch{-q}{q}{m-1}}
        {\qpoch{q}{q}{m}}\\
&=\frac{q^m\qpoch{-1}{q}{m}}
        {\qpoch{q}{q}{m}}.
\end{align*}
For the non-overlined-maximum model, at least one copy of $m$
must be non-overlined; one additional overlined copy is permitted.
Thus the copies of $m$ contribute
$q^m(1+q^m)/(1-q^m)$.  Each smaller part $j$ may occur
with an optional overlined copy and any number of non-overlined
copies.  Hence the generating function for the first branch is
\[
\frac{q^m(1+q^m)}{1-q^m}
 \prod_{j=1}^{m-1}\frac{1+q^j}{1-q^j}
 =\frac{q^m(-q;q)_m}{(q;q)_m}.
\]
For an empty first branch, both factors are $1$.  An ordinary
second branch of maximum $n$ contributes
$q^n/(q;q)_n$, and tower parts greater than $m+n$ contribute
$1/(q^{m+n+1};q)_\infty$.  This proves the double-series expressions
in \eqref{eq:U} and \eqref{eq:V}.

As in the proof of Theorem~\ref{thm:ordinary}, expand the tower
first and sum over the two side partitions.  Applying the
$q$-binomial theorem \eqref{eq:q-binomial-background}, with
$a=-q$ and then $a=0$, both times with $t=q^{k+1}$, gives
\begin{align*}
V(q)
&=\sum_{k\geq0}\frac{q^k}{(q;q)_k}
 \left(\sum_{m\geq0}\frac{(-q;q)_m q^{(k+1)m}}{(q;q)_m}\right)
 \left(\sum_{n\geq0}\frac{q^{(k+1)n}}{(q;q)_n}\right)\\
&=\sum_{k\geq0}
 \frac{q^k(-q^{k+2};q)_\infty}
 {(q;q)_k(q^{k+1};q)_\infty^2}\\
&=\frac{(-q;q)_\infty}{(q;q)_\infty^2}
 \sum_{k\geq0}q^k\frac{(q;q)_k}{(-q;q)_{k+1}}.
\end{align*}
For the remaining sum, the elementary identity
\[
\frac{(q;q)_k}{(-q;q)_k}
-\frac{(q;q)_{k+1}}{(-q;q)_{k+1}}
=\frac{2q^{k+1}(q;q)_k}{(-q;q)_{k+1}}
\]
shows, on summing over $k\geq0$, that
\[
V(q)=\frac{(-q;q)_\infty}{2q(q;q)_\infty^2}
 \left(1-\frac{(q;q)_\infty}{(-q;q)_\infty}\right),
\]
which is the product formula in \eqref{eq:V}.

For $U(q)$, the same calculation uses $(-1;q)_m$ in place
of $(-q;q)_m$, so the $m$-sum uses
\eqref{eq:q-binomial-background} with $a=-1$.  This gives
\begin{align*}
U(q)
&=\sum_{k\geq0}
 \frac{q^k(-q^{k+1};q)_\infty}
 {(q;q)_k(q^{k+1};q)_\infty^2}\\
&=\frac{(-q;q)_\infty}{(q;q)_\infty^2}
 \sum_{k\geq0}q^k\frac{(q;q)_k}{(-q;q)_k}.
\end{align*}
The last sum also telescopes.  Indeed, for $k\geq1$,
\[
 (1-q^k)\frac{(q;q)_{k-1}}{(-q;q)_{k-1}}
 =(1+q^k)\frac{(q;q)_k}{(-q;q)_k}.
\]
Consequently, for every $M\geq0$,
\[
 (1+q)\sum_{k=0}^M q^k\frac{(q;q)_k}{(-q;q)_k}
 =2-(1-q^{M+1})\frac{(q;q)_M}{(-q;q)_M}.
\]
Taking coefficientwise limits yields
\[
 (1+q)\sum_{k\geq0}q^k\frac{(q;q)_k}{(-q;q)_k}
 =2-\frac{(q;q)_\infty}{(-q;q)_\infty}.
\]
Substituting this directly into the preceding expression for $U(q)$,
we obtain
\[
\begin{aligned}
U(q)
 &=\frac{(-q;q)_\infty}{(1+q)(q;q)_\infty^2}
   \left(2-\frac{(q;q)_\infty}{(-q;q)_\infty}\right)\\
 &=\frac1{1+q}\left(
   \frac{2(-q;q)_\infty}{(q;q)_\infty^2}
   -\frac1{(q;q)_\infty}\right),
\end{aligned}
\]
which proves \eqref{eq:U} without a theta identity.

The same telescoping limit also has a classical signed-square
representation.  Jacobi's theta identity (see
\cite[p.~90]{Jacobi1829} and
\cite[(2.2.12)]{AndrewsTheory}) states that
\begin{equation}\label{eq:jacobi-theta}
\frac{(q;q)_\infty}{(-q;q)_\infty}
 =\sum_{j\in\mathbb Z}(-1)^j q^{j^2}.
\end{equation}
Together with the telescoping limit, it gives
\begin{equation}\label{eq:squares}
(1+q)\sum_{k\ge0}q^k
 \frac{\qpoch{q}{q}{k}}{\qpoch{-q}{q}{k}}
=1+2\sum_{j\ge1}(-1)^{j+1}q^{j^2}.
\end{equation}
Thus \eqref{eq:squares} provides an alternative route to the
same product evaluation.  The relations
\eqref{eq:comp1} and \eqref{eq:comp2}
follow immediately from the product formulas.
\end{proof}
\begin{proof}[Proof of Corollary~\ref{cor:positive}]
For $m\geq1$, subtract the two first-side factors.  This gives
\[
\frac{q^m\qpoch{-1}{q}{m}-q^m\qpoch{-q}{q}{m}}
     {\qpoch{q}{q}{m}}
=\frac{q^m\qpoch{-q}{q}{m-1}}
      {\qpoch{q}{q}{m-1}}.
\]
The final factor counts an overpartition with exactly one
occurrence of its maximum $m$, which is overlined, and with
arbitrary overpartition parts smaller than $m$.
Multiply this difference by the second-branch factor
$q^n/(q;q)_n$ and the tower factor
$1/(q^{m+n+1};q)_\infty$, then sum over $m\geq1$ and $n\geq0$.
This gives \eqref{eq:H}.
\end{proof}

\section{Proofs of the parity-restricted identities}
\label{sec:proofs-parity}

\begin{proof}[Proof of Theorem~\ref{thm:mixed-centers}]
For fixed distinguished entries $m,2n$, the two even branches
contribute $1/((q^2;q^2)_m(q^2;q^2)_n)$, while the distinguished
entries contribute $q^{m+2n}$.  The odd tower has parts at least
$2m+2n+1$, so its generating function is
$1/(q^{2m+2n+1};q^2)_\infty$.  This gives the first expression
in \eqref{eq:mixed-series}.

Apply the $q$-binomial theorem \eqref{eq:q-binomial-background}
with base $q^2$, $a=0$, and $t=q^{2m+2n+1}$ to expand the
tower factor:
\[
\frac{1}{(q^{2m+2n+1};q^2)_\infty}
 =\sum_{k\geq0}\frac{q^{(2m+2n+1)k}}{(q^2;q^2)_k}.
\]
Substituting this into the double sum and gathering the powers
of $q$ gives
\[
W(q)=\sum_{k\geq0}\frac{q^k}{(q^2;q^2)_k}
\left(\sum_{m\geq0}\frac{q^{(2k+1)m}}{(q^2;q^2)_m}\right)
\left(\sum_{n\geq0}\frac{q^{(2k+2)n}}{(q^2;q^2)_n}\right).
\]
Apply \eqref{eq:q-binomial-background} again, with base $q^2$
and $a=0$, first at $t=q^{2k+1}$ and then at $t=q^{2k+2}$:
\[
\sum_{m\geq0}\frac{q^{(2k+1)m}}{(q^2;q^2)_m}
 =\frac{1}{(q^{2k+1};q^2)_\infty},\qquad
\sum_{n\geq0}\frac{q^{(2k+2)n}}{(q^2;q^2)_n}
 =\frac{1}{(q^{2k+2};q^2)_\infty}.
\]
Since
\[
(q^{2k+2};q^2)_\infty
 =\frac{(q^2;q^2)_\infty}{(q^2;q^2)_k},\qquad
(q^{2k+1};q^2)_\infty
 =\frac{(q;q^2)_\infty}{(q;q^2)_k},
\]
and $(q;q)_\infty=(q;q^2)_\infty(q^2;q^2)_\infty$,
we obtain
\[
W(q)=\sum_{k\geq0}\frac{q^k}
 {(q^2;q^2)_\infty(q^{2k+1};q^2)_\infty}
 =\frac{1}{(q;q)_\infty}\sum_{k\geq0}q^k(q;q^2)_k.
\]
Finally, in the Rogers--Fine identity
\cite[p.~223, (9.1.1)]{AndrewsBerndt}, replace the base by $q^2$,
set $\alpha=\tau=a$, and let $\beta\to0$. This specialization gives
\[
 \sum_{k\geq0}a^k(a;q^2)_k
 =\sum_{j\geq0}(-1)^j a^{3j}q^{j(3j-1)}(1+aq^{2j}).
\]
Putting $a=q$ and using
\[
 3j+j(3j-1)=3j^2+2j
\]
gives Ramanujan's false theta identity
\cite[Entry~9.5.2]{AndrewsBerndt} (see also
\cite[Sec.~1]{AhlgrenKimLovejoy}):
\begin{equation}\label{eq:ramanujan-odd}
\sum_{k\geq0}q^k(q;q^2)_k
 =\sum_{j\geq0}(-1)^j q^{3j^2+2j}(1+q^{2j+1}).
\end{equation}
This proves the last equality in \eqref{eq:mixed-series}.
\end{proof}

\begin{proof}[Analytic proof of Theorem~\ref{thm:parity-tower-refinement}]
Marking each tower part by $z$ replaces the tower factor in the
preceding proof by $1/(zq^{2m+2n+1};q^2)_\infty$.
Its $q$-binomial expansion introduces a factor $z^k$ for a
tower of length $k$. The sums over $m$ and $n$ are unchanged.
Consequently, the same calculation gives
\[
W(z,q)=\sum_{k\geq0}\frac{z^k q^k}
 {(q^2;q^2)_\infty(q^{2k+1};q^2)_\infty}
 =\frac{1}{(q;q)_\infty}
  \sum_{k\geq0}z^k q^k(q;q^2)_k.
\]
The reciprocal products count even parts and odd parts at least
$2r+1$, respectively. The factor $q^r$ shifts the weight by $r$.
\end{proof}

\begin{proof}[Combinatorial proof of Theorem~\ref{thm:parity-tower-refinement}]
Fix a mixed-center tripod of weight $N$ with $r$ tower parts.
Write it as $(m,2n;\alpha',\beta',\gamma)$. We construct a partition
of $N-r$ whose odd parts are at least $2r+1$.

Halve the parts of $\alpha'$ and conjugate the resulting partition.
It has at most $m$ parts, so append zeros to obtain exactly $m$
entries. Double each entry and add $2r+1$. This gives the odd parts.
Likewise, halve the parts of $\beta'$, conjugate, and append zeros
to obtain exactly $n$ entries. Double each entry and add $2r+2$.
This gives the even parts greater than $2r$.

For the tower, subtract $2m+2n+1$ from each of its $r$ parts and
halve the resulting nonnegative even integers. Conjugate the
partition formed by the positive entries and double its parts.
Since the partition before conjugation has at most $r$ parts,
this gives even parts at most $2r$. The total weight of the three
groups is
\[
|\alpha'|+m(2r+1)+|\beta'|+n(2r+2)
 +|\gamma|-r(2m+2n+1)=N-r.
\]

For the inverse, split the partition into odd parts, even parts
greater than $2r$, and even parts at most $2r$. The first two groups
contain $m$ and $n$ parts, respectively. In each group, subtract
the shift, halve, discard zeros, conjugate, and double the resulting
parts. This recovers $\alpha'$ and $\beta'$. Their parts are bounded by
$2m$ and $2n$, respectively, because the lists before conjugation have
at most $m$ and $n$ entries. For the third group, halve and conjugate,
then append zeros to obtain $r$ entries. Doubling these entries and
adding $2m+2n+1$ recovers the $r$ odd tower parts, all greater than
$2m+2n$.

The allowed even and odd parts therefore give
\[
\sum_{N\geq0}w_r(N)q^N
 =\frac{q^r}{(q^2;q^2)_\infty(q^{2r+1};q^2)_\infty}
 =\frac{q^r(q;q^2)_r}{(q;q)_\infty}.
\]
Multiplying by $z^r$ and summing over $r$ gives
\eqref{eq:mixed-tower-refinement}.
\end{proof}

\begin{proof}[Proof of Corollary~\ref{cor:mixed-partition-sum}]
Use the partition generating function for $p(k)$ in
\eqref{eq:mixed-series} and compare coefficients.
Nonnegativity follows from the defining double sum in
Theorem~\ref{thm:mixed-centers}, whose summands have nonnegative
coefficients.
\end{proof}

\begin{proof}[Proof of Corollary~\ref{cor:mixed-pentagonal}]
Multiply \eqref{eq:mixed-series} by $(q;q)_\infty$ and
apply \eqref{eq:euler-pentagonal}.  The coefficient of $q^N$
on the left is the sum in
\eqref{eq:mixed-pentagonal-recurrence}.  On the right,
$(-1)^k q^{3k^2+2k}$ and $(-1)^k q^{3k^2+4k+1}$ give
exactly the two asserted nonzero cases.  They do not overlap:
\[
3(3k^2+2k)+1=(3k+1)^2,\qquad
3(3k^2+4k+1)+1=(3k+2)^2,
\]
and these positive square roots have different residues modulo $3$.
Hence the coefficient is zero whenever $3N+1$ is not a square.
For $N\equiv2,4\pmod5$, the number $3N+1$ is
congruent to $2,3\pmod5$, respectively; neither residue is a
square modulo $5$.
\end{proof}

\begin{proof}[Proof of Theorem~\ref{thm:even-dilation}]
Directly from the definitions,
\begin{align*}
 T(z/q,q^2)
 &=\sum_{m,n\geq0}\frac{q^{2m+2n}}
 {(q^2;q^2)_m(q^2;q^2)_n
  ((z/q)q^{2m+2n+2};q^2)_\infty}\\
 &=\sum_{m,n\geq0}\frac{q^{2m+2n}}
 {(q^2;q^2)_m(q^2;q^2)_n
  (zq^{2m+2n+1};q^2)_\infty}
 =E(z,q).
\end{align*}
The substitution has no negative $q$-powers: an ordinary
tripod with $r$ tower parts has weight at least $r$.
Thus every term $z^rq^N$ in $T$ becomes
$z^rq^{2N-r}$, and comparison of coefficients proves
\eqref{eq:weight-dilation}.
\end{proof}

\begin{proof}[Proof of Corollary~\ref{cor:even-center-series}]
Substituting \eqref{eq:tower-refinement} into
\eqref{eq:even-dilation-generating} yields
\eqref{eq:even-tower-refinement}.  Setting $z=1$ then
gives \eqref{eq:even-series}.

To obtain \eqref{eq:even-single}, use the finite $q$-binomial
identity \cite[(17.2.35)]{DLMF} with base $q^2$:
\[
(q^2;q^2)_m
 =\sum_{j=0}^m(-1)^j q^{j(j+1)}
  \genfrac{[}{]}{0pt}{}{m}{j}_{q^2},
\qquad
\genfrac{[}{]}{0pt}{}{m}{j}_{q^2}
 =\frac{(q^2;q^2)_m}
 {(q^2;q^2)_j(q^2;q^2)_{m-j}}.
\]
Therefore
\[
\sum_{m\geq0}q^m(q^2;q^2)_m
 =\sum_{j\geq0}(-1)^j q^{j(j+1)}
  \sum_{m\geq j}q^m\genfrac{[}{]}{0pt}{}{m}{j}_{q^2}.
\]
For $m=j+k$, we have
\[
 \genfrac{[}{]}{0pt}{}{j+k}{j}_{q^2}
 =\frac{(q^{2j+2};q^2)_k}{(q^2;q^2)_k}.
\]
Applying \eqref{eq:q-binomial-background} with base $q^2$,
$a=q^{2j+2}$, and series argument $q$, we obtain
\begin{align*}
\sum_{m\geq j}q^m\genfrac{[}{]}{0pt}{}{m}{j}_{q^2}
&=q^j\sum_{k\geq0}
 \frac{(q^{2j+2};q^2)_kq^k}{(q^2;q^2)_k}\\
&=q^j\frac{(q^{2j+3};q^2)_\infty}{(q;q^2)_\infty}
 =\frac{q^j}{(q;q^2)_{j+1}}.
\end{align*}
Hence
\[
\begin{aligned}
\sum_{m\geq0}q^m(q^2;q^2)_m
&=\sum_{j\geq0}\frac{(-1)^jq^{j^2+2j}}{(q;q^2)_{j+1}}\\
&=\frac1q\sum_{j\geq1}
 \frac{(-1)^{j-1}q^{j^2}}{(q;q^2)_j}.
\end{aligned}
\]
For each power of $q$, only finitely many $m$ and $j$
contribute, so the rearrangement is valid.
\end{proof}

\begin{proof}[Proof of Corollary~\ref{cor:parity-modfive}]
Setting $r=0$ in \eqref{eq:even-tower-refinement} and
\eqref{eq:mixed-tower-refinement} gives
$e_0(2k)=p_2(k)$ and $w_0(k)=p(k)$.
Setting $r=1$ in the same identities gives
\[
 e_1(2j+1)=p_2(j)-p_2(j-1),\qquad
 w_1(j)=p(j-1)-p(j-2),
\]
where $p(-1)=p(-2)=p_2(-1)=0$.
The partial sums telescope to $p_2(5N+4)$ and
$p(5N+4)$, respectively.  Both are divisible by $5$ by
\eqref{eq:p2modfive}, \eqref{eq:jacobi-cube}, and
\eqref{eq:ramanujan-five}, as in the proof of
Corollary~\ref{cor:ordinary-modfive}.
\end{proof}

\section{Proofs of the signed-series results}

All rearrangements of the defining double sums below are valid
coefficientwise: the summands of $F_{a,b,c}$, $E_{a,b,c}$, and
$W_{a,b,c}$ begin in degrees $m+n$, $2m+2n$, and $m+2n$,
respectively, while all denominator factors have constant term $1$.

\begin{proof}[Proof of Theorem~\ref{thm:signed-denominators}]
Since interchanging the two side indices $m,n$ also interchanges
$a,b$, we may suppose that $b=1$.  To evaluate the sum over $n$,
first use
\[
\frac1{(cq^{m+n+1};q)_\infty}
 =\frac{(cq;q)_{m+n}}{(cq;q)_\infty}
 =\frac{(cq;q)_m(cq^{m+1};q)_n}{(cq;q)_\infty}.
\]
The $q$-binomial theorem \eqref{eq:q-binomial-background}, with
parameter $cq^{m+1}$ and series argument $q$, now yields
\begin{align*}
F_{a,1,c}(q)
&=\frac1{(cq;q)_\infty}
  \sum_{m\geq0}\frac{q^m(cq;q)_m}{(aq;q)_m}
  \sum_{n\geq0}\frac{(cq^{m+1};q)_n q^n}{(q;q)_n}\\
&=\frac1{(cq;q)_\infty(q;q)_\infty}
  \sum_{m\geq0}\frac{q^m(cq;q)_m(cq^{m+2};q)_\infty}
  {(aq;q)_m}\\
&=\frac1{(q;q)_\infty}
  \sum_{m\geq0}\frac{q^m}{(aq;q)_m(1-cq^{m+1})}.
\end{align*}
For the last equality we used
\[
(cq;q)_\infty=(cq;q)_m(1-cq^{m+1})
(cq^{m+2};q)_\infty.
\]

If $(a,c)=(1,1)$, the last sum is the ordinary tripod series,
and its coefficients are nonnegative.  For $(a,c)=(-1,1)$,
the factorization
\[
(q;q)_\infty(-q;q)_m
  =(q^2;q^2)_m(q^{m+1};q)_\infty
\]
turns the sum into \eqref{eq:signed-minus-plus-plus}.
For $(a,c)=(1,-1)$, use
\[
(q;q)_\infty=(q;q)_m(1-q^{m+1})
(q^{m+2};q)_\infty
\]
and $(1-q^{m+1})(1+q^{m+1})=1-q^{2m+2}$.
This gives \eqref{eq:signed-plus-plus-minus}.
Finally, if $(a,c)=(-1,-1)$, the same splitting gives a
factor $(q;q)_{m+1}(-q;q)_{m+1}$ in the denominator.  Since
\[
(q;q)_{m+1}(-q;q)_{m+1}=(q^2;q^2)_{m+1},
\]
we obtain \eqref{eq:signed-minus-plus-minus}.
Each of the three resulting formulas consists of nonnegative
powers of $q$ multiplied by reciprocals of products of factors
$1-q^j$.  Therefore every summand, and hence each stated series,
has nonnegative integer coefficients.
\end{proof}

\begin{proof}[Proof of Theorem~\ref{thm:even-signed-positive}]
The symmetry $E_{a,b,c}=E_{b,a,c}$ allows us to suppose
$b=1$ when $c=1$.  Fix $m\geq0$.  Splitting the odd tower
product gives
\[
\frac1{(q^{2m+2n+1};q^2)_\infty}
=\frac{(q^{2m+1};q^2)_n}
 {(q^{2m+1};q^2)_\infty}.
\]
Apply the $q$-binomial theorem \eqref{eq:q-binomial-background}
with base $q^2$, parameter $q^{2m+1}$, and argument $q^2$.
It follows that
\begin{align*}
&\sum_{n\geq0}\frac{q^{2n}}
 {(q^2;q^2)_n(q^{2m+2n+1};q^2)_\infty}\\
&\qquad=\frac1{(q^{2m+1};q^2)_\infty}
 \sum_{n\geq0}\frac{(q^{2m+1};q^2)_nq^{2n}}{(q^2;q^2)_n}\\
&\qquad=\frac{(q^{2m+3};q^2)_\infty}
 {(q^{2m+1};q^2)_\infty(q^2;q^2)_\infty}\\
&\qquad=\frac1{(1-q^{2m+1})(q^2;q^2)_\infty}.
\end{align*}
Substituting this evaluation into the defining double sum yields
\begin{equation}\label{eq:even-parity-positive-expansion}
E_{a,1,1}(q)=\frac1{(q^2;q^2)_\infty}
 \sum_{m\geq0}\frac{q^{2m}}
 {(aq^2;q^2)_m(1-q^{2m+1})}.
\end{equation}

For $a=1$, every factor in the denominator has the form
$1-q^j$, so each summand has nonnegative integer coefficients.
For $a=-1$, note that
\begin{align*}
&(q^2;q^2)_\infty(-q^2;q^2)_m\\
&\qquad=(q^2;q^2)_m(q^{2m+2};q^2)_\infty
             (-q^2;q^2)_m\\
&\qquad=(q^4;q^4)_m(q^{2m+2};q^2)_\infty.
\end{align*}
Thus \eqref{eq:even-parity-positive-expansion} becomes
\[
E_{-1,1,1}(q)
=\sum_{m\geq0}\frac{q^{2m}}
 {(q^4;q^4)_m(q^{2m+2};q^2)_\infty
  (1-q^{2m+1})},
\]
and the same nonnegativity conclusion holds.  In both cases,
the $m=0$ term equals
$1/((1-q)(q^2;q^2)_\infty)$; its expansion has a positive
coefficient in every degree.  All remaining terms are
nonnegative, proving strict positivity.  Symmetry in $a,b$
covers the asserted cases with $a=1$.

It remains to consider the odd tower sign $c=-1$.  Replacing
$q$ by $-q$ leaves $q^{2m+2n}$ and the even-branch factors
unchanged, but changes each odd-tower factor
$1-q^{2m+2n+1+2j}$ into $1+q^{2m+2n+1+2j}$.
Hence
\[
E_{a,b,-1}(q)=E_{a,b,1}(-q).
\]
When $m+n\geq1$, the numerator of the corresponding summand
is divisible by $q^2$.  Thus only $m=n=0$ contributes to
$[q]E_{a,b,-1}(q)$.  Its contribution is
\[
[q]\frac1{(-q;q^2)_\infty}
=[q]\frac1{(1+q)(1+q^3)(1+q^5)\cdots}=-1.
\]
Therefore none of these $c=-1$ series is coefficientwise
nonnegative.
\end{proof}

\begin{proof}[Proof of Theorem~\ref{thm:mixed-signed-positive}]
We first treat $a=1$.  For fixed $n$, split the tower product
at $m$:
\[
\frac1{(cq^{2m+2n+1};q^2)_\infty}
 =\frac{(cq^{2n+1};q^2)_m}
 {(cq^{2n+1};q^2)_\infty}.
\]
Applying the $q$-binomial theorem \eqref{eq:q-binomial-background}
with base $q^2$, parameter $cq^{2n+1}$, and argument $q$ gives
\begin{align*}
&\sum_{m\geq0}\frac{q^m}
 {(q^2;q^2)_m(cq^{2m+2n+1};q^2)_\infty}\\
&\qquad=\frac1{(cq^{2n+1};q^2)_\infty}
 \sum_{m\geq0}\frac{(cq^{2n+1};q^2)_mq^m}{(q^2;q^2)_m}\\
&\qquad=\frac{(cq^{2n+2};q^2)_\infty}
 {(cq^{2n+1};q^2)_\infty(q;q^2)_\infty}.
\end{align*}
Consequently,
\[
W_{1,b,c}(q)
=\frac1{(q;q^2)_\infty}
 \sum_{n\geq0}\frac{q^{2n}(cq^{2n+2};q^2)_\infty}
 {(bq^2;q^2)_n(cq^{2n+1};q^2)_\infty}.
\]

Suppose first that $c=1$.  We will use Gauss's
triangular-number identity \cite[(2.2.13)]{AndrewsTheory},
with $q$ replaced by $-q$:
\begin{equation}\label{eq:gauss-triangular}
\sum_{j\geq0}q^{j(j+1)/2}
 =\frac{(q^2;q^2)_\infty}{(q;q^2)_\infty}.
\end{equation}
The product splitting
\[
(q^{2n+2};q^2)_\infty
 =\frac{(q^2;q^2)_\infty}{(q^2;q^2)_n}
\]
then gives
\begin{equation}\label{eq:mixed-parity-positive-tower}
W_{1,b,1}(q)
=\frac{(q^2;q^2)_\infty}{(q;q^2)_\infty}
 \sum_{n\geq0}\frac{q^{2n}}
 {(q^2;q^2)_n(bq^2;q^2)_n
  (q^{2n+1};q^2)_\infty}.
\end{equation}
By \eqref{eq:gauss-triangular}, the product in front of the
sum in \eqref{eq:mixed-parity-positive-tower} has nonnegative
integer coefficients.  If $b=1$, the remaining denominator
contains only factors $1-q^j$, so every term of the sum is
also nonnegative.  For $b=-1$,
\[
(q^2;q^2)_n(-q^2;q^2)_n=(q^4;q^4)_n,
\]
and the same reasoning applies.  This establishes the two
cases $W_{1,b,1}$.

Now let $c=-1$.  Factor the products at the first $n$ odd
terms and use
\[
\begin{aligned}
(q;q^2)_\infty
 &=(q;q^2)_n(q^{2n+1};q^2)_\infty,\\
(q^{2n+1};q^2)_\infty(-q^{2n+1};q^2)_\infty
 &=(q^{4n+2};q^4)_\infty.
\end{aligned}
\]
The general fixed-$n$ expression therefore reduces to
\begin{equation}\label{eq:mixed-parity-negative-tower}
W_{1,b,-1}(q)=\sum_{n\geq0}
\frac{q^{2n}(-q^{2n+2};q^2)_\infty}
 {(bq^2;q^2)_n(q;q^2)_n
  (q^{4n+2};q^4)_\infty}.
\end{equation}
For $b=1$, every denominator factor is of the form $1-q^j$,
and the numerator is a product of factors $1+q^j$.  Hence the
coefficients are nonnegative.  For $b=-1$, the only additional
issue is the factor
\begin{equation}\label{eq:odd-even-pairing}
\frac1{(q;q^2)_n(-q^2;q^2)_n}
\in\mathbb Z_{\geq0}[[q]].
\end{equation}
We prove \eqref{eq:odd-even-pairing} by grouping the finite
products.  When $n=0$, the quotient equals $1$, so assume
$n\geq1$.  Every $j\in\{1,\ldots,n\}$ can be written uniquely
as $j=2^hu$, with $u$ odd.  Thus, for each odd $u\leq n$,
let $H\geq0$ be maximal with $2^Hu\leq n$.  The factors
of $(-q^2;q^2)_n$ associated with this $u$ are
\[
\prod_{h=0}^{H}(1+q^{2^{h+1}u}).
\]
The factor $(1-q^u)$ also occurs in $(q;q^2)_n$, since
$u\leq n\leq2n-1$.  Pairing it with this entire chain gives
\[
\begin{aligned}
&\frac1{(1-q^u)\prod_{h=0}^{H}(1+q^{2^{h+1}u})}\\
&\qquad=\frac{1+q^u}{1-q^{2^{H+2}u}},
\end{aligned}
\]
where the equality follows successively from
$(1-x)(1+x)=1-x^2$.  The quotient on the right has
nonnegative integer coefficients.  Each factor of
$(-q^2;q^2)_n$ occurs in exactly one such chain.  The unpaired
factors of $(q;q^2)_n$ have the form $1-q^u$ for odd
$n<u\leq2n-1$; their reciprocals also have nonnegative
coefficients.  Writing $H(u)$ for the maximal exponent in the
chain belonging to an odd $u\leq n$, this argument gives the
explicit factorization
\[
\begin{aligned}
&\frac1{(q;q^2)_n(-q^2;q^2)_n}\\
&\quad=\prod_{\substack{1\leq u\leq n\\u\ \mathrm{odd}}}
\frac{1+q^u}{1-q^{2^{H(u)+2}u}}
\prod_{\substack{n<u\leq2n-1\\u\ \mathrm{odd}}}
\frac1{1-q^u}.
\end{aligned}
\]
Every factor on the right has nonnegative integer coefficients.
This proves \eqref{eq:odd-even-pairing}, and hence the positivity of
$W_{1,-1,-1}(q)$.

It remains to treat $a=-1$, $b=c=1$.  We now sum over
$n$ first.  The same fixed-$m$ application of the $q$-binomial
theorem used in the proof of
Theorem~\ref{thm:even-signed-positive} gives
\[
\sum_{n\geq0}\frac{q^{2n}}
 {(q^2;q^2)_n(q^{2m+2n+1};q^2)_\infty}
 =\frac1{(1-q^{2m+1})(q^2;q^2)_\infty}.
\]
The outer sum has numerator $q^m$, rather than the $q^{2m}$
of the even-center model, and therefore
\[
\begin{aligned}
W_{-1,1,1}(q)
&=\frac1{(q^2;q^2)_\infty}
 \sum_{m\geq0}\frac{q^m}
 {(-q^2;q^2)_m(1-q^{2m+1})}\\
&=\sum_{m\geq0}\frac{q^m}
 {(q^4;q^4)_m(q^{2m+2};q^2)_\infty
  (1-q^{2m+1})}.
\end{aligned}
\]
The second equality uses the same product factorization as
in that proof; each summand again has nonnegative integer
coefficients.

Finally, consider $W_{-1,b,-1}(q)$ for either $b=1$ or
$b=-1$.  To find the coefficient of $q^3$, only pairs
$(m,n)$ with $m+2n\leq3$ can contribute.  The pairs
$(0,0)$ and $(1,0)$ contribute $-2$ and $-1$,
respectively: the first follows by expanding
$1/(-q;q^2)_\infty$ through degree $3$, and the second
from the factor $q/(1+q^2)$.  The pairs $(3,0)$ and
$(1,1)$ each contribute $1$ from their leading monomials.
The remaining pairs $(2,0)$ and $(0,1)$ contribute nothing
to $q^3$, because their product corrections begin in degree
at least $2$ beyond their leading power $q^2$.
It follows that
\[
[q^3]W_{-1,b,-1}(q)=-2-1+1+1=-1.
\]
Thus neither of these two series is coefficientwise
nonnegative, completing the proof.
\end{proof}

\section{Final comments}

The mixed-center bijection gives a direct proof of
\eqref{eq:mixed-tower-refinement}. It would be interesting to find
corresponding proofs of the ordinary and even-center refinements
\eqref{eq:tower-refinement} and \eqref{eq:even-tower-refinement}.

The positivity results in
Theorems~\ref{thm:signed-denominators},
\ref{thm:even-signed-positive}, and
\ref{thm:mixed-signed-positive} are proved analytically.
It would be interesting to identify suitable subclasses of
restricted or colored partitions and prove the corresponding
coefficient inequalities by explicit, weight-preserving injections.
In cases where the signed denominators do not immediately give
ordinary partition classes, a signed partition interpretation
followed by a sign-reversing involution might provide an
alternative.  Similar combinatorial approaches to the open
positivity conjectures~\ref{conj:double-signed} and
\ref{conj:parity-double-signed} would be especially welcome.

The alternating-sign and growth assertions in
Conjecture~\ref{conj:alternating} are another natural direction
for further investigation.  An independent analytic argument, or
a combinatorial model that explains the signs, would be valuable.

\end{document}